\documentclass[reqno]{amsart}
\newcommand\thedatum {December 30, 2026}
\newcommand \datum {\hfill {\small{\red{Version of \thedatum}}}}%xxx
\usepackage{amssymb,latexsym}
\usepackage{amsmath}
\usepackage{hyperref}
\usepackage{graphicx}
\usepackage[dvipsnames]{xcolor} \colorlet{GREEN}{green}\colorlet{BLACK}{black} \colorlet{BLUE}{blue}
\usepackage{enumerate}
\usepackage{enumitem}
\numberwithin{equation}{section}
\theoremstyle{plain}
 \newtheorem{theorem}{Theorem}[section]
 \newtheorem{lemma}[theorem]{Lemma}
 \newtheorem{proposition}[theorem]{Proposition}
 \newtheorem{corollary}[theorem]{Corollary}
\theoremstyle{definition}
\theoremstyle{remark}

\DeclareMathOperator{\csf}{csf}
\DeclareMathOperator{\Map}{Map}
\DeclareMathOperator{\eq}{eq}
\DeclareMathOperator{\width}{width}
\newcommand \ism{\textup{ism}}
\newcommand \Uls{\textup{Uls}}
\newcommand \oi{\textup{Int}^\circ}
\newcommand \upe[1] {#1^{\textup{up}}}
\newcommand \dne[1] {#1_{\textup{dn}}}
\newcommand \Skel[1]{\textup{Skel}(#1)}
\newcommand \LoCov[1]{\textup{LoCov}(#1)}
\newcommand \UpCov[1]{\textup{UpCov}(#1)}
\newcommand \nothing[1] {}
\newcommand \SCDF {\textup{CDF}}
\newcommand \SCDA {\textup{CDA}}

\renewcommand \phi{\varphi}
\newcommand \QQ {{\mathbb Q}}
\newcommand \DD {{\mathbb D}}
\newcommand \RR {{\mathbb R}}
\newcommand \Nplu {{\mathbb N^+}}
\newcommand \Nnul {{\mathbb N_0}}
\newcommand{\tbf}{\textbf}% text bold font
\newcommand{\set}[1]{\{#1\}}% set 
\newcommand \cd[1]{\textup{cd}(#1)}
\newcommand \Con [1] {\textup{Con}(#1)}  
\newcommand \FSubR [1] {\textup{FSubR}(#1)}  
\newcommand \Jir [1] {\textup{Ji}(#1)}
\newcommand \Mir [1] {\textup{Mi}(#1)}
\newcommand \Jr [1] {\textup{Jr}(#1)}
\newcommand \Mr [1] {\textup{Mr}(#1)}

\newcommand \IrrEdge [1] {\textup{IrrEdge}(#1)}
\newcommand \Edge [1] {\textup{Edge}(#1)}
\renewcommand \epsilon{\varepsilon}
\newcommand\doi[1]{\color{green}DOI=#1\color{black}}
\newcommand \myORCID{\href{https://orcid.org/0000-0001-9990-3573}{\raisebox{6pt}{\mygreen{ORCID} } }}
\newcommand \red[1]{{\textcolor{red}{#1}\color{black}}}
\newcommand \mygreen [1] {{\color{green!65!blue}#1\color{black}}}

\newcommand\semmi[1]{}

\begin{document}

\title{Congruence densities of lattices}

\author[G.\ Cz\'edli]{G\'abor Cz\'edli \ \myORCID}
\email{czedli@math.u-szeged.hu}
\urladdr{http://www.math.u-szeged.hu/~czedli/}
\address{University of Szeged, Bolyai Institute. 
Szeged, Aradi v\'ertan\'uk tere 1, HUNGARY 6720}

\begin{abstract} For an $n$-element finite lattice $L=(L,\vee,\wedge)$, the congruence density $\cd L$ of $L$ is defined to be the number of congruence relations of $L$ divided by the maximum possible number of congruences of $n$-element lattices. Let $\SCDF$ denote the set of congruence densities of finite lattices. 
By an earlier result of the author, the topological closure of $\SCDF$ is a countably infinite dually well-ordered monoid with respect to the order and multiplication of real numbers. Recently, G. Gr\"{a}tzer has shown that this closure consists of dyadic rational numbers. 
Here we extend the definition of congruence density to a not necessarily finite lattice $L$: $\cd L$ is defined to be the infimum of the congruence densities of finite sublattices of $L$. 

We prove that the set $\SCDA$ of congruence densities of all lattices is the topological closure of $\SCDF$. Furthermore, for a locally finite lattice $L$, $\cd L>0$ if and only if $L$ is of finite width and all but finitely many of its elements are doubly irreducible.
\end{abstract}

\dedicatory{Dedicated to Katalin S\'arv\'ari}

\thanks{\hfill{\red{\tbf{\datum}}}}%xxx

%06B10(1980 now)Lattice ideals, congruence relations


\maketitle

\section{Introduction}%\label{sect:intro}
Let $\Nplu:=\set{1,2,3,\dots}$ be the set of positive integers, and let $n\in\Nplu$.
The topic of this paper began with a result of Freese~\cite{freese}, who proved that the largest number of congruences of an 
$n$-element lattice $L=(L,\vee,\wedge)$ is $2^{n-1}$; this number is achieved by the $n$-element chain. Later, Mure\c{s}an and Kulin~\cite{muresankulin} and Cz\'edli~\cite{czg864}
determined, for several values of $k$, the $k$-th largest number of congruences of $n$-element lattices and characterized the lattices witnessing these numbers; for more references, see the bibliographic section of Cz\'edli~\cite{czg:acccdL}.

Let $\Con L$ denote the collection of congruences of a lattice $L$.  We define the \emph{congruence density} $\cd L$ of a finite lattice by
\begin{equation}
\cd L:=\frac{|\Con L|}{2^{|L|-1}}.
\label{eq:cdfindef}
\end{equation}
By Freese's above-mentioned result, $0<\cd L\leq 1$.
The concept given in \eqref{eq:cdfindef} was introduced in Cz\'edli~\cite{czg864}. 
Because of its close connection with some lattice constructions (see Cz\'edli~\cite[Lemmas 2--6]{ czg864} for details),  $\cd L$ has turned out to be a useful tool for studying the numbers of congruences of lattices. Furthermore, the concept of $\cd L$ led to some new connections among lattice theory, set theory and topology, and some earlier lattice-theoretic results can also be expressed more naturally in terms of congruence densities. 
For example, the main result of Cz\'edli~\cite{czg-manconplan} can be rephrased as follows: a finite lattice $L$ with $\cd L>1/8$ is planar, while there are nonplanar finite lattices with congruence density $1/8$.

Later, the topological and order-theoretic properties of the set of congruence densities of \emph{finite} lattices became the focus of research. This set is denoted by 
\begin{equation*}
\SCDF:=\set{\cd L: L\text{ is a finite lattice}}.
%\label{eq:CDFdefine}
\end{equation*}
Cz\'edli~\cite{czg:acccdL} proved that the topological closure $\overline\SCDF$ of $\SCDF$ is
\begin{equation}
\text{a dually well-ordered, countably infinite monoid}
\label{eq:scdfmonoid}
\end{equation}
under the usual multiplication and order of real numbers. 
Furthermore, Gr\"{a}tzer has recently written at least eight papers on congruence densities and $\SCDF$. Only  \cite{GGrecentdevelop,GGcdsubsharp,GGdyad} of these  papers are needed here, but note that Gr\"{a}tzer~\cite{GGrecentdevelop}, which has already appeared, gives links to the other six. 
At the time of writing,  Cz\'edli~\cite{czg:acccdL} and  Gr\"{a}tzer~\cite{GGrecentdevelop} are open-access papers, and their bibliographic sections 
indicate that at least fifteen papers have been written on congruence densities and congruence counts of lattices since 2018.

By a \emph{dyadic rational number} we mean a rational number of the form $a/2^b$, where $a$ and $b$ are integers. The dyadic rational numbers form a ring, which we denote by $\DD$. Recall from  Gr\"{a}tzer~\cite{GGrecentdevelop,GGdyad} that the topological closure  $\overline\SCDF$ consists of dyadic numbers only. That is, 
\begin{equation}
\overline\SCDF\subseteq \DD.
\label{eq:dyadic}
\end{equation}

As the key concept in the present paper, we define the \emph{congruence density} of an arbitrary (that is, not necessarily finite) lattice $L$ as follows: let
\begin{equation}
\cd L:=\inf\set{\cd K: K\text{ is a finite sublattice of }L}.
\label{eq:cdinfdef}
\end{equation}
By Corollary \ref{corol:samedens}, to be stated in Section \ref{sect:tools}, \eqref{eq:cdfindef} and \eqref{eq:cdinfdef} give the same value of $\cd L$ whenever $L$ is a finite lattice. 
The present paper deals with the set
\begin{equation*}
\SCDA:=\set{\cd L: L\text{ is a lattice} }
%\label{eq:CDAdefine}
\end{equation*}
of congruence densities of all lattices.

\section{Results}%\label{sect:results}
The results stated in this section are proved in Section~\ref{sect:proving}, after the auxiliary results in Section~\ref{sect:tools}.
In the following theorem, which uses the notation given in \eqref{eq:cdfindef} and 
\eqref{eq:cdinfdef}, 
\emph{countable} means finite or countably infinite.

\begin{theorem}\label{thm:main}
The set $\SCDA$ of congruence densities of all lattices is the topological closure of the set $\SCDF$ of congruence densities of finite lattices. Furthermore, each member of $\SCDA$ is the congruence density of a countable lattice.
\end{theorem}

For a variety $\mathcal W$ of lattices, let $\SCDF(\mathcal W)$ and $\SCDA(\mathcal W)$ denote the sets of congruence densities of finite lattices and of all lattices in $\mathcal W$, respectively. That is,
\begin{align*}
\SCDF(\mathcal W)&:=\set{\cd L: L\in \mathcal W\text{ and }L\text{ is finite}},\cr
\SCDA(\mathcal W)&:=\set{\cd L: L\in \mathcal W}.
\end{align*}

\begin{corollary}\label{corol:var}
For every variety $\mathcal W$ of lattices, $\SCDA(\mathcal W)$ is a topologically closed, dually well-ordered monoid consisting of dyadic rational numbers. Furthermore, $\SCDA(\mathcal W)$ is the topological closure of $\SCDF(\mathcal W)$.
\end{corollary}

By an \emph{antichain} in $L$, we mean a subset of $L$ that consists of pairwise incomparable elements. 
The \emph{width} of a lattice $L$, denoted by $\width(L)$ and belonging to $\Nplu\cup\set{\infty}$, is the supremum of the cardinalities of finite antichains in $L$. 
For an element $x$ of a lattice $L$, if there are $u,v\in L$ such that $u$ and $v$ are \emph{incomparable} (in notation, $u\parallel v$) and $x=u\vee v$, then $x$ is said to be a \emph{join-reducible} element of $L$. 
Equivalently, $x\in L$ is join-reducible if $x=u\vee v$ for some $u,v\in L\setminus\set{x}$.
The set of these elements is denoted by $\Jr L$. \emph{Meet-reducible} elements are defined dually, and $\Mr L$ stands for the set of meet-reducible elements of $L$.

\begin{proposition}\label{prop:iffinthree}
If $L$ is a lattice such that $\Jr L$, $\Mr L$ and $\width(L)$ are all finite, then $\cd L>0$. 
\end{proposition}

It is not clear whether the converse holds; we can prove only a weaker statement. A lattice is \emph{locally finite} if each of its finite subsets generates a finite sublattice.

\begin{proposition}\label{prop:ifpositive}
If $L$ is a locally finite lattice such that $\cd L>0$, then $\Jr L$, $\Mr L$ and $\width(L)$ are all finite. 
\end{proposition}

\section{Some tools, old and new}\label{sect:tools}
As usual, $\Nplu:=\set{1,2,3,\dots}$ is the set of positive integers, $\Nnul:=\set 0\cup\Nplu$, $\QQ$ is the set of rational numbers, and $\RR$ is the set of real numbers.  

Recently, Gr\"atzer \cite{GGrecentdevelop,GGcdsubsharp} has proved the following result; in fact, he proved more, but only the following statement is needed here.

\begin{lemma}[Gr\"atzer \cite{GGrecentdevelop}  and \cite{GGcdsubsharp}]\label{lemma:ggext}
If $S$ is a sublattice of a finite lattice $L$, then $\cd L\leq \cd S$.
\end{lemma}

This lemma immediately implies the following fact.

\begin{corollary}\label{corol:samedens}
 For a finite lattice $L$,  \eqref{eq:cdfindef} and \eqref{eq:cdinfdef} give the same congruence density $\cd L$.
\end{corollary}

Lemma~\ref{lemma:ggext}, Corollary~\ref{corol:samedens}, and \eqref{eq:cdinfdef} immediately imply the following statement.

\begin{corollary}\label{corol:extcdless}
If $S$ is a sublattice of a lattice $L$, then $\cd L\leq \cd S$.
\end{corollary}

For $u\in L$, we denote by $\UpCov u$ the \emph{set of upper covers} of $u$. In symbols,
\[
\UpCov u:=\set{x\in L: u\prec x}.
\]
Dually, the \emph{set of lower covers} of $u\in L$ is denoted by
\[
\LoCov u:=\set{x\in L: x\prec u}.
\]
The \emph{skeleton} of $L$ is
\begin{equation}
\Skel L:=\Mr L\cup\Jr L\cup\bigcup_{u\in \Jr L}\LoCov u\cup\bigcup_{u\in \Mr L}\UpCov u.
\label{eq:SkelDef}
\end{equation}
For a chain $L$,  $\Skel L=\emptyset$. However, if a finite lattice $L$ is not a chain, then 
\begin{equation}
\Skel L\text{ \ is a sublattice of \ }L,
\label{eq:skelsublat}
\end{equation}
as shown in Cz\'edli Cz\'edli~\cite[(5.2)]{czg:acccdL} (and as can also be seen directly).
We say that a finite lattice $L$ has \emph{reducible bounds} if $0_L\in\Mr L$ and $1_L\in \Jr L$. 

\begin{lemma}[{Cz\'edli~\cite[Lemma 5.3]{czg:acccdL}}]\label{lemma:noboundsK}
Each finite non-chain lattice $L$ contains an interval $K$ such that $K$, as a lattice in its own right, has reducible bounds and $\cd K=\cd L$.
\end{lemma}

\begin{figure}[ht] 
\centerline{ \includegraphics[width=0.9\textwidth]{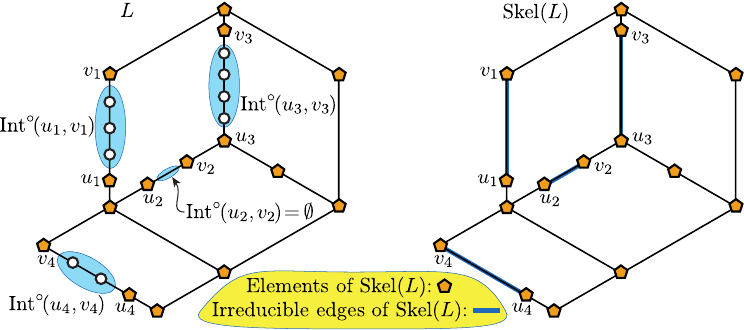}} \caption{Illustration of Lemma~\ref{lemma:skeldistdec}}\label{fig1}
\end{figure}

An element $x$ of a lattice $L$ is \emph{join-irreducible} if there exists $y\in L$ with $y<x$ and for any $u,v\in L$, $x=u\vee v$ implies $x\in\set{u,v}$. (The role of $y$ is to exclude the possibility that $x=0_L$, if $L$ has a bottom element.) The set of these elements is denoted by $\Jir L$, while $\Mir L$ is the set of  \emph{meet-irreducible elements}, defined dually.
For $x,y$ in a lattice $L$, if $y$ covers $x$ (written as $x\prec y$), then we call the pair $(x,y)$ an \emph{edge} of $L$. Denote by $\Edge L$ the \emph{set of edges} of $L$. We allow the notation $\Edge\emptyset$; it means the empty set.
We call $(u,v)\in\Edge L$ an \emph{irreducible edge} of $L$ if $u\in\Mir L$ and $v\in\Jir L$. We denote the \emph{set of irreducible edges} of $L$ by
\[
\IrrEdge L:=\set{(u,v): (u,v)\in\Edge L, \ u\in\Mir L,\ v\in\Jir L}.
\]
Note that for a nonsingleton finite lattice $L$, $\IrrEdge L$ can be empty. For an infinite lattice $L$, $\IrrEdge L$ and $\Edge L$ are meaningful concepts, but even $\Edge L$ can be empty.
We use 
\[
\oi_L(u,v):=\set{x\in L: u< x\text{ and } x<v}
\]
to denote the \emph{open interval} determined by $u,v\in L$; this interval may be empty. 
The following lemma, which improves Cz\'edli~\cite[Lemma 5.2]{czg:acccdL}, is illustrated by Figure \ref{fig1}, where $L$ is drawn on the left and $\Skel L$ has exactly four irreducible edges.

\begin{lemma}\label{lemma:skeldistdec}
For each finite lattice $L$ with reducible bounds, denoting $\Skel L$ by $S$, we have
\begin{equation}
L=S \mathrel{\dot\cup} \dot\bigcup_{(u,v)\in\IrrEdge {S}}\oi_L(u,v), 
\label{eq:skeldistdec}
\end{equation}
where $\dot\cup$ and $\dot\bigcup$ denote disjoint unions. 
Furthermore, each of the open intervals $\oi_L(u,v)$ 
occurring in \eqref{eq:skeldistdec} 
is a chain or the empty set.
\end{lemma}

\begin{proof}
Let $y\in L$.
Since $0_L, 1_L\in S$, $S$ is a sublattice of $L$ by \eqref{eq:skelsublat}, and $S$ is finite, we can define
\begin{equation*}
\upe y:=\bigwedge \set{x\in S: y\leq x}\in S
\text{ \ and \ }\dne y:=\bigvee \set{x\in S: x\leq y}\in S.
\end{equation*}
Note that, for $y\in L$,
\begin{equation}
\dne y\text{ is the largest }s\in S\text{ such that }s\leq y,\text{ and dually for }\upe y.
\label{eq_propupedne}
\end{equation}

By Cz\'edli~\cite[Lemma 5.2]{czg:acccdL},  $[u,v]_L$ is a chain for each $(u,v)\in\Edge S$. Since $\IrrEdge S\subseteq \Edge S$ and $\oi_L(u,v)\subseteq [u,v]_L$, the last sentence of Lemma~\ref{lemma:skeldistdec} follows.

Denote the big union occurring in the equality in \eqref{eq:skeldistdec} by $H$, and let $x\in L\setminus S$.
Since $x\notin S$ but $\dne x, \upe x\in S$, we have that $x\notin \set{\dne x, \upe x}$. Hence, 
by the first paragraph of the proof of Lemma 5.2 in Cz\'edli~\cite[Lemma 5.2]{czg:acccdL},  
\begin{equation}
(u,v):=(\dne x,\upe x)\in \Edge S\text{ \ and \ }x\in\oi_L(u,v).
\label{eq:uvoiLuv}
\end{equation}
We claim that $u\in\Mir L$ and $v\in\Jir L$. 
Consequently, once this claim is proved, we obtain the following statement for later reference:
\begin{equation}
\text{for }x\in L\setminus S,\quad (\dne x,\upe x)\in\IrrEdge S\text{ and }x\in\oi_L(\dne x, \upe x).
\label{eq:dneupexirredge}
\end{equation}
By duality, it suffices to deal with $u=\dne x$. Since $u<x$, there is $z\in L$ such that $u\prec_L z\leq x$. So if $u$ were not 
meet-irreducible, then $z$ would belong to $\Skel L=S$ by 
\eqref{eq:SkelDef}, which defines $\Skel L$, 
and $u<z\leq \dne x=u$ would be a contradiction. 
Hence $(u,v)\in\IrrEdge S$, and therefore $x\in H$. 
Hence $L\subseteq S\cup H$.  The converse inclusion is clear, whereby $L=S\cup H$. 
If we had an element $x\in S\cap H$, then $u<x<v$ would hold for some  $(u,v)\in\IrrEdge S$, but $x\in S$ with $u<x<v$  would contradict the fact that $(u,v)\in\Edge S$. Hence $L=S\mathrel{\dot\cup} H$ is a disjoint union.

Finally, to see that the big union in \eqref{eq:skeldistdec} is a disjoint one, assume that there are $(u,v)$, $(u',v')\in\IrrEdge S$ such that $(u,v)\neq (u',v')$ but $\oi_L(u,v)\cap \oi_L(u',v')\neq\emptyset$. By duality, we may assume $u\neq u'$. Furthermore, we may assume that $u<u\vee u'$. Pick $x\in \oi_L(u,v)\cap \oi_L(u',v')$. Since $u,u'<x$, we have that $u<u\vee u'\leq x<v$. Thus, since $S$ is a sublattice by \eqref{eq:skelsublat}, $u\vee u'\in S$ and $u<u\vee u'<v$, which contradicts the fact that $(u,v)\in\IrrEdge S\subseteq \Edge S$. 
Consequently, the open intervals occurring in \eqref{eq:skeldistdec} are pairwise disjoint, and we have proved Lemma~\ref{lemma:skeldistdec}. 
\end{proof}

For a finite lattice $L$ with $S:=\Skel L$, we define the \emph{chain size function}
\begin{equation}
\csf_L\colon \IrrEdge S\to \Nnul,\quad (u,v)\mapsto |\oi_L(u,v)|;
\label{eq_csfdef}
\end{equation}
here $\IrrEdge\emptyset:=\emptyset$, and for $\Skel L=\emptyset$, $\csf_L$ is the empty function.

The following lemma confirms the intuition suggested by Hasse diagrams.

\begin{lemma}\label{lemma:csfdetermines}
Each finite lattice $L$ with reducible bounds is determined, up to isomorphism, by $S:=\Skel L$ and the chain size function $\csf_L$ defined in \eqref{eq_csfdef}.
\end{lemma}

\begin{proof} Assume that $L'$ is another finite lattice with reducible bounds such that $L'$ has the same skeleton as $L$ and $\csf_{L'}=\csf_L$. 
Denote the identity map of $S$ by $\phi_0$. 
For $(u,v)\in\IrrEdge S$, $\oi_L(u,v)$ and $\oi_{L'}(u,v)$
are chains with the same number $\csf_L(u,v)=\csf_{L'}(u,v)$ of elements by Lemma~\ref{lemma:skeldistdec}. Hence, there is a unique order isomorphism $\phi_{u,v}\colon \oi_L(u,v)\to \oi_{L'}(u,v)$. By \eqref{eq:skeldistdec},
\begin{equation*}
\phi:=\phi_0 \mathop{\dot\cup} \mathop{\dot\bigcup}_{(u,v)\in\IrrEdge {S}}\phi_{u,v} \colon L\to L'
\end{equation*}
is a bijection.
For $x,y,\dots\in L$, we often write $x',y',\dots$ instead of $\phi(x), \phi(y),\dots$, respectively. 

To show that $\phi$ is order-preserving, assume that $x,y\in L$ with $x<y$. 
There are four cases to consider.
If $x,y\in S$, then $x'=x<y=y'$ is clear.  

Next, assume that $x\in S$ but $y\notin S$. With  $(u,v):=(\dne y,\upe y)$,  \eqref{eq:dneupexirredge} yields that $(u,v)\in\IrrEdge S$ and $y\in\oi_L(u,v)$.
Thus $y'=\phi_{u,v}(y)\in \oi_{L'}(u,v)$. 
By \eqref{eq_propupedne} and $u=\dne y$, $x\leq u<y$. Hence $x'=x\leq u\leq y'$. 

The case where $y\in S$ but $x\notin S$ follows by duality. 

Finally, assume that neither $x$ nor $y$ is in $S$. 
As earlier,  \eqref{eq:dneupexirredge} implies that $y\in \oi_L(u,v)$ with $(u,v):=(\dne y,\upe y)\in\IrrEdge S$. Similarly, $x\in \oi_L(p,q)$ with $(p,q):=(\dne x,\upe x)\in\IrrEdge S$. We can assume that $(p,q)\neq(u,v)$, since otherwise $x'=\phi_{p,q}(x)=\phi_{u,v}(x)\leq \phi_{u,v}(y)=y'$. Since $x<y$, there is an integer $k\in\Nplu$ and a sequence $(b_0,b_1,\dots,b_k)$ of $k+1$ elements of $L$ such that
\begin{equation}
x=b_0\prec_L b_1\prec_L\dots \prec_L b_{k-1}\prec_L b_k=y.
\label{eq:chnbifromx2y}
\end{equation}
The elements of $\oi_L(p,q)$ are doubly irreducible (that is, both join-irreducible and meet-irreducible), and the sequence begins with $b_0=x$ in $\oi_L(p,q)$. 
As long as $b_i\in\oi_L(p,q)$, $b_{i+1}$ is uniquely determined as the unique upper cover of $b_i$ in $L$. Since $y=b_k\notin \oi_L(p,q)$, the sequence exits $\oi_L(p,q)$. Hence there is $i\in\set{0,\dots,k-1}$ 
such that $b_0,\dots,b_i\in \oi_L(p,q)$, $b_i$ is the maximal element of $\oi_L(p,q)$, and $b_{i+1}$ is $q$, the unique upper cover of $b_i$ in $L$. 
We have seen that $q\in S$ is an intermediate element of the sequence
\eqref{eq:chnbifromx2y}. Thus $q<y$. This inequality, $q\in S$,  $u=\dne y$, and \eqref{eq_propupedne} imply that $q\leq u$.
By the previous cases, $\phi$ preserves each of the inequalities $x\leq q$, $q\leq u$, and $u\leq y$. Hence,  
$x'\leq q'=q$, $q=q'\leq u'=u$, and $u=u'\leq y'$. Thus $x'\leq y'$ by transitivity, and we have seen that $\phi$ preserves the relation $\leq$.

By interchanging the roles of $L$ and $L'$ and replacing the component maps $\phi_{u,v}$ by their inverses, we see that $\phi^{-1}$ also preserves the order.
Thus $L$ and $L'$ are order-isomorphic, and therefore they are isomorphic lattices. This completes the proof of Lemma~\ref{lemma:csfdetermines}.
\end{proof}

For a lattice $K$ and distinct elements $u,v\in K$, we denote by $\eq(u,v)$ the equivalence relation on $K$ whose only nonsingleton class is $\set{u,v}$.

\begin{lemma}\label{lemma:equv} For any lattice $K$ and every 
$(u,v)\in\IrrEdge K$, $\eq(u,v)$ is a congruence of $K$.
\end{lemma}

\begin{proof}
Let $(u,v)\in\IrrEdge K$. Then $v$ is the only upper cover of $u$ by the definition of an irreducible edge. 
Aiming for a contradiction, suppose that there is a $b\in K$ such that
\begin{equation}
b\vee u\neq b\vee v \text{ \ and \ }\set{b\vee u,b\vee v}\neq \set{u,v}.
\label{eq:nscJbkK}
\end{equation}
Then $b\nleq u$, and so $u < b\vee u$. 
If we had $v\nleq(b\vee u)$, then $u\leq v\wedge (b\vee u)<v$ and $u\prec v$ would imply $u=v\wedge (b\vee u)$, which would contradict $u\in\Mir K$. 
Thus $v\leq b\vee u$. Hence $b\vee v=b\vee (u\vee v)=(b\vee u)\vee v=b\vee u$, a contradiction.
Thus no element $b\in K$ satisfies \eqref{eq:nscJbkK}. This means that for  every $b\in K$, the map $K\to K$, $x\mapsto b\vee x$ preserves $\eq(u,v)$. So if $(c_1,c_2)\in \eq(u,v)$ and $(d_1,d_2)\in \eq(u,v)$, then, writing $x\equiv y$ instead of $(x,y)\in\eq(u,v)$ and applying the just-proved preservation property first with $b=d_1$ and then with $b=c_2$, 
$
c_1\vee d_1\equiv c_2\vee d_1 \equiv c_2\vee d_2
$.
By transitivity, this shows that join preserves $\eq(u,v)$. Since so does meet by duality, $\eq(u,v)$ is a congruence, completing the proof of Lemma~\ref{lemma:equv}.
\end{proof}

\begin{lemma}\label{lemma-cdSkelestimate}
If $L$ is a finite lattice with reducible bounds, then 
$\cd L \geq 2^{1-|\Skel L|}$.
\end{lemma}

\begin{proof} Let $S:=\Skel L$ and $s:=|S|=|\Skel L|$.
Let $b\in L\setminus S$.  From the definition of $\Skel L$, given in \eqref{eq:SkelDef}, and $1_L\in\Jr L$, we obtain that $b\neq 1_L$. Furthermore, since $b\notin S$, we have $b\notin \Mr L$. Thus $b\in\Mir L$. Denote by $b'$ the unique upper cover of $b$. We claim that $b'$ is join-irreducible. Indeed, $0_L\leq b<b'$, and if $b'$ were join-reducible, then $b\in\LoCov{b'}$ and \eqref{eq:SkelDef} would imply $b\in S$, a contradiction. 
Thus $(b,b')\in\IrrEdge L$. By Lemma~\ref{lemma:equv}, 
$\eq(b,b')$ is a congruence. Denote by $\Con L$ the congruence lattice of $L$. Since $\eq(b,b')$ is an atom in the lattice of equivalences of (the underlying set of) $L$, we have obtained that
\begin{equation}
\text{for every }b\in L\setminus S,\quad \eq(b,b')\text{ is an atom of }\Con L.
\label{eq:bbprmatom}
\end{equation}

It is well known that $\Con L$ is a distributive lattice. By \eqref{eq:bbprmatom}, this distributive lattice has at least $|L\setminus S|$ atoms. Known results imply that for $n\in\Nnul$,
\begin{equation}
\text{if a distributive lattice  }D\text{ has at least }n\text{ atoms, then }|D|\geq 2^n.
\label{eq:mntmlrsbl}
\end{equation}
Indeed, for $n\geq 2$, $n$ distinct atoms in a distributive lattice generates a $2^n$-element Boolean sublattice, while \eqref{eq:mntmlrsbl} is obvious for $n\in\set{0,1}$.
Combining \eqref{eq:bbprmatom} and \eqref{eq:mntmlrsbl}, it follows that $|\Con L|\geq 2^{|L\setminus S|}$. Hence
\begin{equation*}
\cd L=\frac{|\Con L|}{2^{|L|-1}}\geq \frac{2^{|L\setminus S|}}{2^{|L|-1}} = \frac{2^{|L| - |S|}}{2^{|L|-1}}=2^{1-|S|},
\end{equation*}
completing the proof of Lemma~\ref{lemma-cdSkelestimate}.
\end{proof}

We order the functions with domain $\IrrEdge S$ pointwise, that is, for functions  $f$ and $g$ from $\IrrEdge S$ to $\Nnul$,
\[
f\leq g\overset{\textup{def}}\iff f(u,v)\leq g(u,v)\text{ for all }(u,v)\in\IrrEdge S.
\]

\begin{lemma}\label{lemma:LextKcsf} 
Assume that $L$ and $K$ are finite lattices with reducible bounds and that these two lattices share a common skeleton,  $S:=\Skel L=\Skel K$. Then $\csf_L\leq \csf_K$ implies that $L$ is isomorphic to a sublattice of $K$.
\end{lemma}

\begin{proof}[Proof of Lemma \ref{lemma:LextKcsf}] 
Assume that $\csf_L\leq \csf_K$. For each $(u,v)\in\IrrEdge S$, 
delete $\csf_K(u,v)-\csf_L(u,v)$ elements of $\oi_K(u,v)$, and let $H$ be the set of the remaining elements. Since finitely many doubly irreducible elements have been deleted, $H$ is a sublattice of $K$. It is straightforward to see that $\Skel H=S$ and $\csf_H=\csf_L$. (For instance, even if all elements in $\oi_K(u,v)$  for an edge $(u,v)\in\IrrEdge S$ are deleted, if $u$ is meet-irreducible, it remains so, and if $u$ is an upper cover of a meet-reducible element, it remains so; see Figure~\ref{fig1}.)
Hence Lemma~\ref{lemma:csfdetermines} implies that $H\cong L$, completing the proof of Lemma~\ref{lemma:LextKcsf}.
\end{proof}

We quote the following lemma from Cz\'edli~\cite{czg:acccdL}. The function $f\colon (0,1]_\RR\to \Nplu$ denotes the function defined in \cite{czg:acccdL} immediately before Lemma 5.5. This function, whose explicit definition is not needed here, grows very rapidly as $p$ tends to zero.

\begin{lemma}[{Cz\'edli~\cite[Lemma 5.5]{czg:acccdL}}]\label{lemma:smallskeleton}
For each $p\in(0,1]_\RR$, if $L$ is a finite lattice with $\cd L \geq p$, then $|\Skel L|\leq f(p)$.
\end{lemma}

\begin{lemma}\label{lemma:strghtng}
Let $(A_n:n\in\Nplu)$ be a sequence of finite algebras such that,
for each $n\in\Nplu$, $A_n$ is isomorphic to a subalgebra of
$A_{n+1}$. Then there exists a sequence $(B_n:n\in\Nplu)$ of
algebras such that $B_n\cong A_n$ for all $n\in\Nplu$, and
$B_k$ is a subalgebra of $B_n$ whenever $k\leq n$ in $\Nplu$.
\end{lemma}

Note that we do not assume that the algebras in Lemma~\ref{lemma:strghtng} have a finite signature.
Having no reference at hand, we include a proof.

\begin{proof}[Proof of Lemma~\ref{lemma:strghtng}]
For $n\in\Nplu$, let $k_n:=|A_n|$, and let
$U_n:=\set{1,2,\dots,k_n}$. For an algebra $M$, let
$\Uls(M)$ denote the \emph{underlying set} of $M$.
Let $X_n$ be the collection of all $n$-tuples
$(C_1,\dots,C_n)$ of algebras such that $C_i\cong A_i$
and $\Uls(C_i)=U_i$ for all $i\in\set{1,2,\dots,n}$,
and $C_j$ is a subalgebra of $C_{j+1}$ for all
$j\in\set{1,2,\dots,n-1}$.

Every algebra with underlying set $U_i$ that is isomorphic to $A_i$ is obtained by transporting the operations of $A_i$ along a bijection from $\Uls(A_i)$ to $U_i$. Since there are exactly $k_i!$ such bijections, there are at most $k_i!$ such algebras. Hence $X_n$ is finite.

Clearly, $X_1\neq\emptyset$. Let $n>1$.
To see that $X_n$ is nonempty, let $D_n:=A_n$.
Then select a subalgebra $D_{n-1}$ of $D_n$ such that
$D_{n-1}\cong A_{n-1}$. If $n-1>1$, then select a
subalgebra $D_{n-2}$ of $D_{n-1}$ such that
$D_{n-2}\cong A_{n-2}$. Continuing in this way, we
obtain an increasing chain
\[
D_1\subseteq D_2\subseteq\dots\subseteq D_n
\]
of subalgebras of $D_n=A_n$ such that $D_i\cong A_i$
for all $i\in\set{1,2,\dots,n}$.

Let $\lambda_1\colon\Uls(D_1)\to U_1$ be a bijection.
In other words, we label the elements of $D_1$ by the
numbers $1,\dots,k_1$ in an injective manner, and
$\lambda_1$ describes this labeling.
Since $|\Uls(D_2)|=k_2$, we can extend $\lambda_1$
to a bijection $\lambda_2\colon\Uls(D_2)\to U_2$.
In the next step, provided that $n>2$, we extend
$\lambda_2$ to a bijection
$\lambda_3\colon\Uls(D_3)\to U_3$.
Continuing in this way, we finally obtain a bijection
$\lambda_n\colon\Uls(D_n)\to U_n$.

For each $i\in\set{1,2,\dots,n}$, transporting the
operations of $D_i$ along $\lambda_i$ to the set $U_i$,
we obtain an algebra $C_i$ with $\Uls(C_i)=U_i$ such
that $\lambda_i\colon D_i\to C_i$ is an isomorphism.
Since $\lambda_n$ extends each $\lambda_i$ and
isomorphisms map subalgebras to subalgebras, $C_j$ is
a subalgebra of $C_{j+1}$ for all
$j\in\set{1,2,\dots,n-1}$.
Also, $C_i\cong D_i\cong A_i$ for all
$i\in\set{1,2,\dots,n}$.
Hence $(C_1,\dots,C_n)\in X_n$, proving that $X_n$
is nonempty.

For $n\leq m$ in $\Nplu$, define the
\emph{initial segment map}
\[
\ism_{m,n}\colon X_m\to X_n,\qquad
(C_1,\dots,C_m)\mapsto(C_1,\dots,C_n).
\]
Clearly, $\ism_{n,n}$ is the identity map on $X_n$,
and for $i\leq j\leq k$ in $\Nplu$, we have
\[
\ism_{j,i}\circ\ism_{k,j}=\ism_{k,i}.
\]
Hence the sets $X_n$, $n\in\Nplu$, together with the
maps $\ism_{j,i}$, $i\leq j$ in $\Nplu$, form an
inverse system.
By the well-known fact that the inverse limit of an inverse system of finite nonempty sets is nonempty, there exists a choice function
\[
h\colon\Nplu\to\bigcup_{n\in\Nplu}X_n
\]
such that $h(n)\in X_n$ for all $n\in\Nplu$ and
$\ism_{m,k}(h(m))=h(k)$ whenever $k\leq m$ in $\Nplu$.

Finally, for each $n\in\Nplu$, let $B_n$ be the last
component of the $n$-tuple $h(n)$.
By construction, $B_n\cong A_n$.
Let $k\leq n$ in $\Nplu$.
Since $h(n)\in X_n$, the $k$th component of the
$n$-tuple $h(n)$ is a subalgebra of $B_n$.
This subalgebra is $B_k$, since
$\ism_{n,k}(h(n))=h(k)$.
This completes the proof of Lemma~\ref{lemma:strghtng}.
\end{proof}

An infinite sequence $\vec a=(a_n:n\in\Nplu)$ in a poset is \emph{weakly increasing} if $a_n\leq a_{n+1}$ for all $n\in\Nplu$. If $k_1<k_2<k_3<\dots$ is a strictly increasing sequence in $\Nplu$, then $(a_{k_i}:i\in\Nplu) = (a_{k_1}, a_{k_2}, a_{k_3}, \dots)$ is a \emph{subsequence} of $\vec a$. 
For a set $X$, let $\Map(X,\Nnul)$ denote the set of all maps from $X$ to $\Nnul$. With respect to the pointwise order, $\Map(X,\Nnul)$ is a poset. Namely, for $f,g\in \Map(X,\Nnul)$, $f\leq g$ means that $f(y)\leq g(y)$ for all $y\in X$. 
The following lemma is a consequence of standard results.

\begin{lemma}\label{lemma:Mapquo}
For every finite set $X$, each infinite sequence in the poset $\Map(X,\Nnul)$ has a weakly increasing infinite subsequence. 
\end{lemma}

\begin{proof} Let $k:=|X|$. Writing $X$ in the repetition-free form $X=\set{x_1,\dots, x_k}$, each map $f\colon X\to \Nnul$ corresponds to the $k$-tuple $(f(x_1),\dots, f(x_k))$ of nonnegative integers. Thus the poset $\Map(X,\Nnul)$ is isomorphic to the $k$th direct power of the poset $(\Nnul,\leq)$. Note that the poset $(\Nnul,\leq)$ is a well-quasiordered set, that is, it has no infinite antichain and no strictly decreasing infinite sequence. By Higman~\cite[Theorem 2.3]{higman}, this property is preserved under taking direct products of finitely many factors. Hence the poset $\Map(X,\Nnul)$ is a well-quasiordered set. Since any infinite sequence in a well-quasiordered set has a weakly increasing subsequence by Nash-Williams~\cite{nashwil}, the proof is complete. 
\end{proof}

\section{Proving the results}\label{sect:proving}

\begin{lemma}[Main Lemma]\label{lemma:main} \

\textup{(A)} $0\in\RR$ is the congruence density of a countably infinite distributive lattice. 

\textup{(B)} Let $\vec L:=(L_n:n\in \Nplu)$ be a sequence of finite lattices with reducible bounds. If $(\cd{L_n}: n\in\Nplu)$ converges to a positive value $q\in(0,1)_\RR$, then $\vec L$ has an infinite subsequence $(L_{k_i}: i\in \Nplu)$ and there exists a countable lattice $K$ with a sequence of finite sublattices 
$(K_i: i\in \Nplu)$ of $K$ such that
$K_i\cong L_{k_i}$ for all $i\in\Nplu$, $K_i\subseteq K_{i+1}$ for all $i\in\Nplu$, $K$ is the (directed) union
$\bigcup_{i\in \Nplu} K_i$, and $\cd K=q$.

\textup{(C)}  Each accumulation point of $\SCDF$ is the congruence density of a countable lattice.
\end{lemma}

\begin{proof} 
Let $D:=\Nplu\times \Nplu$ be the direct square of the chain $(\Nplu,\leq)$. Then $D$ is a countably infinite distributive lattice. For each $n\in\Nplu$, 
$D_n:=\set{1,\dots,n}\times\set{1,\dots,n}$ is a finite sublattice of $D$. Each pair $(i,j)\in D_n$ with $i,j\geq 2$ belongs to $\Jr{D_n}$, since $(i,j)=(i-1,j)\vee (i,j-1)$. As there are $(n-1)^2$ such pairs, we have $(n-1)^2\leq |\Jr {D_n}|\leq |\Skel {D_n}|$ by the definition of $\Skel{D_n}$, given in \eqref{eq:SkelDef}. Thus it follows from Lemma~\ref{lemma:smallskeleton} that for any $p\in(0,1)_\RR$, if $(n-1)^2>f(p)$, then $\cd{D_n}<p$. This shows that the congruence densities of finite sublattices of $D$ can be arbitrarily small. Therefore, $\cd D=0$, proving part (A) of the lemma.

To prove part (B), assume that $\lim_{n\to \infty}\cd{L_n}=q\in(0,1)_\RR$, where each $L_n$ is a finite lattices with reducible bounds. 
After omitting finitely many initial terms of the sequence (and, in particular, passing to a subsequence), we may assume that $q/2 \leq \cd{L_n}<1$ for all $n\in\Nplu$.

Note that later in the proof, we pass to a further subsequence of the lattice sequence $\vec L$ twice; the convergence of the corresponding congruence densities to $q$ is preserved at each step. To simplify the notation, we relabel the subsequence at each passage. Hence, instead of $L_{k_i}$, we write $L_i$.

Since  $\cd{L_n}\geq q/2$, Lemma~\ref{lemma:smallskeleton} implies that $|\Skel {L_n}|\leq f(q/2)$, for each $n\in\Nplu$. 
There are only finitely many isomorphism types of lattices with at most $f(q/2)$ elements.  Therefore, applying the infinite pigeonhole principle to the infinitely many lattices $\Skel{L_n}$, at least one isomorphism type occurs infinitely many times. 
Thus, we can take an infinite subsequence of the sequence $\vec L:=(L_n:n\in\Nplu)$ such that any two lattices in the subsequence have isomorphic skeletons. Therefore, after relabeling the members of this subsequence and replacing the lattices $L_n$ with isomorphic copies, we may assume that 
$\Skel{L_n}=S$ is the same lattice for all $n\in\Nplu$. As we have passed to a subsequence, we still have $\lim_{n\to\infty}\cd{L_n}=q$.

Since $S$ is fixed, we can consider the sequence $(\csf_{L_n}:n\in\Nplu)$ of the chain size functions, which are defined in \eqref{eq_csfdef}. 
By applying Lemma~\ref{lemma:Mapquo} to this sequence and the poset 
$\Map(\IrrEdge S,\Nnul)$, we conclude that 
the lattice sequence $\vec L$ has an infinite subsequence such that the corresponding subsequence of
$(\csf_{L_n}:n\in\Nplu)$ is weakly increasing. Passing to this subsequence of the lattice sequence, we can assume that $(\csf_{L_n}:n\in\Nplu)$ is weakly increasing, that is, 
$\csf_{L_n}\leq \csf_{L_{n+1}}$ for all $n\in\Nplu$. Thus, by Lemma \ref{lemma:LextKcsf}, $L_n$ is isomorphic to a sublattice of $L_{n+1}$ for all $n\in\Nplu$.  Lemma~\ref{lemma:strghtng} allows us to choose lattices $K_n$ for $n\in\Nplu$ such that $K_n\cong L_n$ and $K_n$ is a sublattice of $K_{n+1}$ for all $n\in\Nplu$.

Since the lattices $K_n$ form a directed system, we can define their directed union: $K:=\bigcup_{n\in\Nplu} K_n$; it is a countable lattice. Thus, to complete the proof of part (B), it suffices to show that $\cd K=q$.

As the current $\vec L$ is an infinite subsequence of the initial lattice sequence, we have $\lim_{i\to\infty} \cd{L_i}=q$. Thus, since $K_i\cong L_i$ for $i\in\Nplu$, $\lim_{i\to\infty} \cd{K_i}=q$. Since $K_i$ is a sublattice of $K_{i+1}$, Lemma \ref{lemma:ggext} implies that $\cd{K_i}\geq \cd{K_{i+1}}$. Hence $(\cd{K_i}:i\in\Nplu)$ is a weakly decreasing convergent sequence, and so its limit is the infimum of the set $\set{\cd{K_i}:i\in\Nplu}$ and $\cd{K_i}\geq q$ for all $i\in\Nplu$. Therefore, using that each $K_n$ is a sublattice of $K$,
\begin{equation}
\begin{aligned}
\cd K&=\inf\set{\cd H: H\text{ is a finite sublattice of }K}\cr
&\leq\inf\set{\cd{K_i}:i\in\Nplu}=\lim_{n\to\infty}\cd{K_n}=q.
\end{aligned}
\label{eq:fLdfNts}
\end{equation}

To show the converse inequality, let $M$ be a finite sublattice of $K$. Then there exists an index $n\in\Nplu$ such that $M\subseteq K_n$, that is, $M$ is a sublattice of $K_n$. By Lemma~\ref{lemma:ggext}, $\cd M\geq \cd{K_n}$. Since the sequence is weakly decreasing, $\cd M\geq \cd{K_i}$ for all $i\geq n$. Hence
\begin{equation*}
\cd M\geq \lim_{\substack{i\geq n \\ i\to\infty}} \cd{K_i}=\lim_{i\to\infty} \cd{K_i}=q,
\end{equation*}
implying $\cd K\geq q$. This inequality together with its converse, \eqref{eq:fLdfNts}, completes the proof of part (B).

Finally, to prove part (C), let $q$ be an accumulation point of $\SCDF$. Since $\SCDF\subseteq (0,1]_\RR$ and, by Cz\'edli~\cite[Corollary 1.5]{czg:acccdL}, $\SCDF$ has no left accumulation point, it follows that $q\in[0,1)_\RR$. 
First, let $q\in(0,1)_\RR$. 
Then, since every accumulation point of a subset $X$ of $\RR$ is the limit of a convergent sequence of elements of $X$,  there exists a sequence $(L_n:n\in\Nplu)$ of finite lattices such that $\lim_{n\to\infty}\cd{L_n}=q$. 
We may assume that none of the values $\cd{L_n}$ is 1, and therefore none of the lattices $L_n$ is a chain. 
By Lemma~\ref{lemma:noboundsK}, we may assume that the lattices $L_n$ have reducible bounds. Thus part (B) implies that $q=\cd K$ for a countable lattice $K$.

Second, for $q=0$, part (A) applies. The proof of Lemma~\ref{lemma:main} is complete.
\end{proof}

\begin{proof}[Proof of Theorem \ref{thm:main}]
Denote by $T$ the topological closure of $\SCDF$.
Recall that the topological closure of any subset $X$ of $\RR$ 
\begin{equation}
\text{consists of the accumulation points and the elements of }X.
\label{eq:hzNpcVgmg}
\end{equation} 
It follows from Corollary \ref{corol:samedens} that the elements of $\SCDF$ belong to $\SCDA$. So do its accumulation points by Lemma \ref{lemma:main}(C). Hence $T\subseteq \SCDA$.

To show the converse inclusion, let $q\in\SCDA$, and pick a lattice $L$ with $\cd L=q$. Denote the set $\{\cd K:K$ is a finite sublattice of $L\}$ by $Y$. Then $Y\subseteq \SCDF$ and $q=\inf Y$. If $q\in Y$, then $q\in Y\subseteq \SCDF\subseteq T$, as required. If $q\notin Y$, then $q=\inf Y$ is an accumulation point of $Y$. Hence $q$ is an accumulation point of $\SCDF$, and so $q\in T$. 
We have shown that $\SCDA=T$. 

Since the second sentence of Theorem \ref{thm:main} follows from \eqref{eq:hzNpcVgmg} and Lemma \ref{lemma:main}(C), the proof of Theorem~\ref{thm:main} is complete.
\end{proof}

\begin{proof}[Proof of Corollary \ref{corol:var}]
Let $\mathcal W$ be a variety of lattices. We may assume that it is not the trivial variety consisting of singleton lattices only, since otherwise the statement is trivial. Hence $\mathcal W$ contains all distributive lattices.
Let $T$ denote the topological closure of $\SCDF(\mathcal W)$. As a closure, it is topologically closed. By Cz\'edli~\cite[Corollary 1.2.(b2)]{czg:acccdL}, $T$ is a dually well-ordered monoid. It consists of dyadic rational numbers by G.\ Gr\"atzer's recent result; see \eqref{eq:dyadic}. So it suffices to show that $T=\SCDA(\mathcal W)$.

First, let $x\in \SCDA(\mathcal W)$. Then we can select a lattice $L\in\mathcal W$ such that $x=\cd L$. 
Observe that each finite sublattice $K$ of $L$ belongs to $\mathcal W$. If $\cd L$ is equal to $\cd K$ for one of these sublattices, then $x=\cd K\in\SCDF(\mathcal W)\subseteq T$. Otherwise, there are finite sublattices $K_n$ of $L$, for $n\in\Nplu$, such that the infimum occurring in \eqref{eq:cdinfdef}, which equals $\cd L$,  is $\lim_{n\to\infty}\cd{K_n}$. Since the sublattices $K_n$, $n\in\Nplu$, also belong to $\mathcal W$, we have $\cd{K_n}\in\SCDF(\mathcal W)$ and $x=\cd L\in T$. Therefore, $\SCDA(\mathcal W)\subseteq T$. 

Second, let $x\in T$. If $x\in \SCDF(\mathcal W)$, then clearly 
$x\in\SCDA(\mathcal W)$. In particular, $1\in\SCDA(\mathcal W)$.
By Lemma~\ref{lemma:main}(A),  $0\in \SCDA(\mathcal W)$ .
So we may assume that $x\in T\cap(0,1)_\RR$ but $x \notin \SCDF(\mathcal W)$. 
Then, by \eqref{eq:hzNpcVgmg}, $x$ is an accumulation point of $\SCDF(\mathcal W)$. Hence, $x$ is the limit of a sequence whose members are all in $\SCDF(\mathcal W)$. 
Thus there is 
a sequence $(L_n:n\in\Nplu)$ of finite lattices belonging to $\mathcal W$ such that $\lim_{n\to\infty}\cd{L_n}=x$. As $x<1$, we may assume that $\cd{L_n}\neq 1$ for
all $n\in\Nplu$. This means that none of the lattices $L_n$ is a chain. Therefore, since 
varieties are closed under taking sublattices, Lemma \ref{lemma:noboundsK} allows us to assume that each $L_n$ has reducible bounds.
With $K$, its sublattices $K_i$, and indices $k_i$  provided by Lemma~\ref{lemma:main}(B), we have that $K_i\cong L_{k_i}\in\mathcal W$, $\cd K=x$, and $K$ is the directed union of the sublattices $K_i$, $i\in \Nplu$. 
Since varieties are closed under direct limits---see, for instance, Gr\"atzer~\cite[Chapter 3, Exercise 34, p.\ 156]{GGunivalg}---, they are also closed under directed unions.  Thus $K\in \mathcal W$ and $x=\cd K\in \SCDA(\mathcal W)$. 
Therefore, $T\subseteq \SCDA(\mathcal W)$, completing the proof of Corollary \ref{corol:var}.
\end{proof}

\begin{proof}[Proof of Proposition \ref{prop:iffinthree}]
Let $L$ be a lattice with $|\Jr L|$, $|\Mr L|$, and $\width(L)$ all finite. Let $k:=\max\set{|\Jr L|, |\Mr L|,\width(L)}\in\Nplu$. 
We may assume that $L$ is not a chain, since otherwise $\cd L=1$.
Let $\FSubR L$ denote the collection of finite sublattices of $L$ that have reducible bounds. \eqref{eq:cdinfdef} and Lemma \ref{lemma:noboundsK} yield that 
\begin{equation}
\cd  L=\inf\set{\cd K:K\in\FSubR L}.
\label{eq:sufficesFSubR}
\end{equation}
For any $K\in\FSubR L$, since a $\Jr K\subseteq \Jr L$, $\Mr K\subseteq \Mr L$, and every antichain in $K$ is also an antichain in $L$, we have that $|\Jr K|\leq k$, $|\Mr K|\leq k$, and $\width(K)\leq k$. Hence  
\begin{equation}
|\Skel K|\leq k+k+k\cdot k+ k\cdot k= 2k(k+1).
\label{eq:lTlSkel}
\end{equation} 
Indeed, $\LoCov u$ and $\UpCov u$ occurring in \eqref{eq:SkelDef}, which defines $\Skel K$, are antichains in $K$. Hence $|\LoCov u|\leq k$,  $|\UpCov u|\leq k$, and \eqref{eq:SkelDef} imply \eqref{eq:lTlSkel}.

For $K\in\FSubR L$,  
Lemma~\ref{lemma-cdSkelestimate} and \eqref{eq:lTlSkel} imply that $\cd K\geq 2^{1-2k(k+1)}$. Thus $\cd L \geq 2^{1-2k(k+1)}>0$ by \eqref{eq:sufficesFSubR}, completing the proof of  Proposition~\ref{prop:iffinthree}.
\end{proof}

\begin{proof}[Proof of Proposition~\ref{prop:ifpositive}]
First, as a preparation, let $K$ be a finite lattice. 
It is well known (see, for example, Cz\'edli~\cite[(3.4) or (3.6)]{czg:acccdL}) that
$|\Con K|\leq 2^{|\Jir K|}$. Since $K$ is the disjoint union $\Jir K\mathop{\dot\cup} \Jr K\mathop{\dot\cup}\set 0$, we have $|\Jir K|=|K|-|\Jr K|-1$. Hence, for every finite lattice $K$, 
\begin{equation}
\cd K=\frac{|\Con K|}{2^{|K|-1}} \leq 
\frac{2^{|\Jir K|}}{2^{|K|-1}} =
\frac{2^{|K|-|\Jr K|-1}}{2^{|K|-1}} 
= 2^{-|\Jr K|}.
\label{eq:cdKkttmn}
\end{equation}

Next, let $L$ be a locally finite lattice with $\cd L> 0$. 
We may assume that $L$ is not a chain, since otherwise  $\Jr L=\emptyset$, $\Mr L=\emptyset$, and $\width(L)=1$ are obviously finite. Thus $|\Jr L|\geq 1$, $|\Mr L|\geq 1$, and $\width(L)\geq 2$.  

First, for the sake of contradiction, suppose that $\Jr L$ is infinite. For each $n\in\Nplu$, take an $n$-element subset $X$ of $\Jr L$. For each $x\in X$, select $y_x,z_x\in L$ such that $x=y_x\vee z_x$ and $x\notin\set{y_x,z_x}$. Since $L$ is locally finite, the sublattice $K$ generated by 
\[
X\cup\set{y_x: x\in X}\cup\set{z_x:x\in X}
\]
is a finite sublattice, and it is not a chain. Clearly, $X\subseteq \Jr K$, and so $|\Jr K|\geq n$. Hence \eqref{eq:cdKkttmn} implies $\cd K\leq 2^{-n}$. Since $2^{-n}\to 0$ as $n\to\infty$, \eqref{eq:cdinfdef} defining $\cd L$ and \eqref{eq:cdKkttmn}
imply that $\cd L=0$, contradicting the initial assumption. This proves that $\Jr L$ is finite. By duality, so is $\Mr L$. 

By Corollary~\ref{corol:extcdless},  $\cd L\leq \cd K$ for any sublattice $K$ of $L$. 
In particular, since $L$ is not a chain and so one of its sublattices is the four-element Boolean lattice, $\cd L\leq 1/2$ and $ -\log_2 \bigl(\cd L\bigr)\geq 1$.
Hence, Corollary~\ref{corol:extcdless} and \eqref{eq:cdKkttmn} imply  that  for every finite sublattice $K$ of $L$,
\begin{equation}
 |\Jr K|\leq -\log_2 \bigl(\cd K\bigr)\leq -\log_2 \bigl(\cd L\bigr)\leq \lceil  -\log_2 \bigl(\cd L\bigr)\rceil=:t\in\Nplu;
\label{eq:jrkleqt}
\end{equation}
here $\lceil x\rceil$ denotes the least integer greater than or equal to $x$.

Next, aiming at a contradiction, suppose that $\width(L)$ is infinite. For positive integers $c,b_1,\dots,b_c$, let $R(b_1,\dots,b_c)$ be the smallest integer $n$ such that whenever we color the edges of the $n$-element complete (simple, undirected) graph $G$ with $c$ colors $\kappa_1,\dots,\kappa_c$, then there is an $i\in\set{1,\dots,c}$ such that $G$ has a $b_i$-element complete subgraph whose edges are all $\kappa_i$-colored. By Ramsey's theorem \cite{Ramsey}, $R(b_1,\dots,b_c)$ exists. When $b:=b_1=\dots=b_c$, we write 
\[
R_c(b):=R(\overbrace{b,b,\dots,b}^{c\text{ copies}}).
\]
The dual of Cz\'edli~\cite[Lemma 4.4]{czg:acccdL} asserts that for any finite lattice $K$ and for every $3\leq k\in\Nplu$, 
\begin{equation}
\text{if }|\LoCov u|\geq R_{k-1}(k)
\text{ for an element }u\in K\text{, then }\cd K\leq 2^{-k}.
\label{eq:flmnTcdK}
\end{equation}

Now let $k\in \Nplu$ with $k\geq 3$. Note that $t$, defined in \eqref{eq:jrkleqt}, does not depend on $k$. Put $n:=R_t(R_{k-1}(k))$, and select an $n$-element antichain $U$ in $L$. Let $K$ be the sublattice generated by this antichain. As $n>1$, $K$ is not a chain. Since $L$ is locally finite, $K$ is finite. 
Consider the complete graph $G$ on the vertex set $U$; its edges are the two-element subsets of $U$. We color the edges of $G$ with the join-reducible elements of $K$. 
An edge $\set{a,b}$ of the graph, that is, a two-element subset $\set{a,b}$ of the antichain  $U$, is colored by 
$a\vee b$; since $a\parallel b$, the color $a\vee b$ belongs to $\Jr K$. Since $\Jr K\subseteq \Jr L$, we have $|\Jr K|\leq t$ by \eqref{eq:jrkleqt}.
Hence we use at most $t$ colors. Thus we may regard this as a coloring with $t$ available colors (some of which may be unused). 
By Ramsey's theorem, there is a color $c\in\Jr K$ and a complete subgraph on an $r:=R_{k-1}(k)$-element vertex set $H\subseteq U$, all of whose edges have color $c$.
Hence, $H$ is an $r$-element antichain in $K$ and $a_1\vee a_2=c$ for any two distinct (and therefore incomparable) elements $a_1,a_2\in H$. 
For each $a\in H$, pick an element $a'\in K$ such that 
$a\leq a'\prec c$. For distinct $a_1,a_2\in H$, the elements $a_1'$ and $a_2'$ are also distinct. Indeed, if
we had $a_1'=a_2'$, then 
\[
c=a_1\vee a_2\leq a_1'\vee a_2'=a_1'\vee a_1'=a_1'\prec c
\]
would be a contradiction.
Therefore $c\in K$ has at least $|H|=r=R_{k-1}(k)$ lower covers. Hence \eqref{eq:flmnTcdK} implies $\cd K\leq 2^{-k}$. Thus, by \eqref{eq:cdinfdef}, $\cd L\leq 2^{-k}$. Consequently, since $k\in\Nplu$ was an arbitrary integer with $k\geq 3$, we obtain $\cd L\leq 0$. 
This is a contradiction, which proves that $\width(L)$ is finite. The proof of Proposition~\ref{prop:ifpositive} is complete.
\end{proof}


\begin{thebibliography}{99}







\bibitem{czg-manconplan}
Cz\'edli, G\'abor. 
Lattices with many congruences are planar. 
\emph{Algebra Universalis}, 80:16 (2019);
\doi{10.1007/s00012-019-0589-1}
%\nothing{\mr{3918508}, \zbl{1516.06007}}


\bibitem{czgatoms}
Cz\'edli, G\'abor: Atoms and coatoms in three-generated lattices. Novi Sad Journal of Mathematics, Vol. 52, No. 2, 2022, 189--215. 
\doi{10.30755/NSJOM.12402}


\bibitem{czg864}
{Cz\'edli, G\'abor}. 
The largest and all subsequent numbers of congruences of $n$-element lattices. \emph{Ural Mathematical Journal}, 
11 (2025), no.\ 2, 81--99;
\doi{10.15826/umj.2025.2.006}
%\nothing{\mr{5013641}}



\bibitem{czg:acccdL}
Cz\'edli, G\'abor:
Accumulation points of congruence densities of finite lattices.
CUBO, A Mathematical Journal,
Vol. 28, no. 3, pp. 455--478, 2026.
\doi{10.56754/0719-0646.2803.455}



\bibitem{freese}
Freese, Ralph. 
Computing congruence lattices of finite lattices. 
\emph{Proc. Amer. Math. Soc.}, 125 (1997), 3457--3463;
\doi{10.1090/S0002-9939-97-04332-3}
%\nothing{\mr{1451802},\zbl{0885.06003}}


\bibitem{GGunivalg}
Gr\"{a}tzer, George:
Universal Algebra, 2nd edition with updates, Springer-Verlag, 2008.
\doi{10.1007/978-0-387-77487-9}


\bibitem{GGrecentdevelop}
Gr\"{a}tzer, George: 
Congruence density of finite lattices: recent developments.
C. R. Math. Rep. Acad. Sci. Canada Vol. 48 (1) 2026, pp. 1--22


\bibitem{GGcdsubsharp}
Gr\"{a}tzer, George: Congruence density under sublattice inclusion I. A sharp bound. Manuscript.
\url{https://github.com/mertnem/Czedliproblems-/blob/8d222ae438cba3da9ae1831203a548da56da432c/sublattice%20I.pdf
}


\bibitem{GGdyad}
Gr\"{a}tzer, George: Chain subdivisions and the order type of congruence-density spectra. Manuscript. 
\url{https://github.com/mertnem/Czedliproblems-/blob/8d222ae438cba3da9ae1831203a548da56da432c/Order_Types.pdf}


\bibitem{higman}
Higman G.: Ordering by divisibility in abstract algebras. Proc. London Math. Soc. (3), 1952,
vol. 2, pp. 326--336. \doi{10.1112/plms/s3-2.1.326}


\bibitem{muresankulin}
Mure\c{s}an, Claudia; Kulin, J\'ulia: On the largest numbers of congruences of finite lattices. 
\emph{Order}, 37 (2020), 445--460;
\doi{10.1007/s11083-019-09514-2}
%\nothing{\mr{4156313}, \zbl{1456.06005}}

\bibitem{nashwil}
Nash-Williams C. St. J. A.: On Well-Quasi-Ordering Finite Trees. Proceedings of the Cambridge Philosophical Society 59 (1963), 833--835.


\bibitem{Ramsey}
Ramsey,  Frank Plumpton.
On a problem of formal logic.
\emph{Proceedings of the London Mathematical Society}
30 (1930), 264--286;
\doi{10.1112/plms/s2-30.1.264}
 

\end{thebibliography}
\end{document}